\documentclass[12pt]{amsart}

\usepackage[utf8]{inputenc}
\usepackage{amsfonts, amssymb, amsmath, amsthm, enumerate, multicol, xspace, array, multirow, graphicx, bbm,mathtools,color,soul,tikz}
\usetikzlibrary{math}
 
\usepackage{pgf}

\newcommand{\N}{\mathbb{N}}

\newcommand{\Z}{\mathbb{Z}}

\newcommand{\rest}{\upharpoonright}

\renewcommand{\phi}{\varphi}

\definecolor{amethyst}{rgb}{0.6, 0.4, 0.8}
\definecolor{ao}{rgb}{0.0, 0.5, 0.0}
\definecolor{carrotorange}{rgb}{0.93, 0.57, 0.13}
\definecolor{carmine}{rgb}{0.59, 0.0, 0.09}

\newenvironment{lemmaproof}{
  
  \begin{proof}
}{\end{proof}}

\newenvironment{theoremproof}{
  
  \begin{proof}
}{\end{proof}}
 
\newtheorem{prop}{Proposition}[section]

\newtheorem{thm}[prop]{Theorem}

\newtheorem{cor}[prop]{Corollary}

\newtheorem{lem}[prop]{Lemma}

\theoremstyle{definition}

\begin{document}

\title[Borel Edge Coloring 2 Ended Schreier Graphs]{Borel Edge Coloring of Two-Ended Schreier Graphs}
\author[Sam Murray]{Sam Murray}

\maketitle

\begin{abstract}
    We prove any bipartite Schreier graph of a free Borel actions of $A*_F B$ where $[A:F] = [B:F]  = 2$ admit a Borel degree-edge-coloring. We also show that any bipartite Schreier graph of a free Borel action of $\Z\ltimes\Delta$ for $\Delta$ an even order finite group admits a Borel degree-edge-coloring under the assumption that the generating set contains an element of $\Delta$. Under these assumptions, this generalizes the result on the existence of perfect matchings of bipartite Schreier graphs of two-ended groups given by Bowen, Kun, and Sabok \cite{bowen2022perfect}.
\end{abstract}

\section{Introduction}\label{sec:intro}

In a classical graph theory result, Vizing showed that all graphs can be edge-colored using at most $D+1$ many colors \cite{vizing1964estimate}, where $D$ is the maximum degree of the graph. Since any edge-coloring needs at least $D$ many colors, this divides all graphs into two classes: graphs of Vizing class $1$, which require only $D$  many colors to edge color, and graphs of Vizing class $2$, which require $D+1$  many colors. For example, any bipartite regular graph is of Vizing class $1$.

However, in the descriptive context, where the vertex set $X$ of the graph is a standard Borel space, the edge set $G$ is a Borel subset of the product space, and we require the edge-coloring to be a Borel function, a Borel analog of Vizing's theorem does not hold. In fact, by a result of Marks \cite{Marks_2015}, for any $D \geq 2$ there exist $D$ regular trees which cannot be edge-colored with fewer than $2D-1$ many colors ($2D-1$ being $1$ plus the degree of the dual graph). This gives a counterexample to Vizing's theorem using a bipartite regular graph, which was previously in the non-descriptive context Vizing class 1. More generally, in the measurable case, Kun has constructed a $D\geq 3$ regular treeing with no measurable perfect maching \cite{kun2024measurablehalltheoremfails}, which in particular proves that the edge chromatic number of this graph is at least $D +1$ (as a $D$ edge coloring of a regular graph paritions the edges into $D$ perfect matchings).

However, recent result of Grebík \cite{grebik2024measurablevizingstheorem} shows that in the measurable case, Vizing's theorem holds, ie there exists a $D+1$ $\mu$-measurable edge-coloring of $G$. Moreover, if $G$ arises as the Schreier graph of a free Borel action of a polynomial growth group $\Gamma$, Grebík's result can be extended to get a Borel $D+1$ coloring using techniques from Conley and Tamuz \cite{Conley_2020}.

So, a Borel version of Vizing's theorem holds for graphs that are the Schreier graph of a free Borel action of a polynomial growth group, but the distinction between Vizing classes changes: For example, any Schreier graph of a free Borel action of an abelian group with free rank $\geq 2$ has Borel edge chromatic number equal to the maximum degree \cite{weilacher2026boreledgecoloringsfinite}, but, if $X$ is equipped with a standard probability measure $\mu$, then any ergodic action of $\Z$ on $X$ cannot admit a Borel $2$ edge-coloring, as it does not even admit a perfect matching. Previously, a measurable version of Hall's theorem was proved for free pmp actions of abelian groups by  Cie\'sla and Sabok \cite{ciesla2021measurable}.

In the two ended case, Bowen, Kun, and Sabok \cite{bowen2022perfect} gave examples of free actions of $\Z\ltimes\Delta$ for any odd order finite group $\Delta$ for which the Schreier graph has no perfect matching, again using ergodicity. However, they also proved that no such obstruction occurs in the case where $\Delta$ is of even order: if $\Z\ltimes\Delta$ is equipped with a generating set which makes the Cayley graph bipartite, then the corresponding Schreier graph of any Borel free action of $\Z\ltimes\Delta$ will have a Borel perfect matching. Moreover, Weilacher \cite{weilacher2026boreledgecoloringsfinite} proved that for even order abelian $\Delta$, any bipartite Schreier graph of a Borel free action of $\Delta\times\Z$ will have a Borel $D$ coloring, where $D$ is the maximum degree.

We further characterize when free actions of a two-ended group are in Vizing class $1$. A theorem of C.T.C Walls shows that any two-ended group is either of the form $A *_F B$ where $F$ is index $2$ in both $A$ and $B$, or of the form $\Z\ltimes \Delta$ where $\Delta$ is finite \cite[Lemma 4.1]{walls_lemma}. For groups of the first form, we show any bipartite Schreier graph must be of Vizing class 1:
\begin{thm}
    Let $\Gamma$ be a finitely generated group of the form $\Gamma = A *_F B$ where $F$ is index 2 normal subgroup in both $A$ and $B$. If $\Gamma$ acts freely and in a Borel way on a standard Borel space $X$, and $S\subseteq \Gamma$ is a finite set of generators such that the resulting Schreier graph $G$ is bipartite, then $G$ admits a Borel $|S|$ edge coloring.
\end{thm}

For groups of the second form, we prove the following case:

\begin{thm}
    Suppose that $\Gamma = \Z\ltimes\Delta$ acts in a Borel way on standard Borel space $X$, and $S$ is a finite symmetric generating set with the property that the corresponding Schreier graph $G$ is bipartite. Then, if $S\cap \Delta \neq \emptyset$, then there exists a Borel $|S|$ coloring of $G$.
\end{thm}

\section{Preliminaries and Notation}\label{sec:prelim}

A Borel graph $G$ on standard Borel space $X$ is componentwise \textbf{$k$-ended} if in each connected component $C\subseteq$ of $G$, there exists a finite subset of vertices $F$ where the induced graph on $C\setminus F$ has $k$ infinite connected components, and for any finite collection of vertices $F\subseteq X$, there are at most $k$ infinite connected components of the induced graph on $C\setminus F$. Say that $G$ is infinitely ended if it is not $k$-ended for any $k$.

If $G$ is the specifically the Schreier graph of a free Borel action of a finitely generated group $\Gamma$, then each connected component will be a copy of the Cayley graph on $\Gamma$. In this case, Stallings' theorem \cite{Stallings1971} (see also \cite{Tserunyan2018ADC}) on ends of groups applies, and all components of $G$ will either have 0, 1, 2, or infinitely many ends.

In the case where $\Gamma$ is two-ended, then $\Gamma = \Z \ltimes \Delta$ for some finite group $\Delta$. Assume $\Gamma$ is equipped with a symmetric set of generators $S$ that make the corresponding Cayley graph bipartite. Bowen,  Kun and Sabok \cite{bowen2022perfect} proved that if $\Delta$ has odd order, there exists free totally ergodic action on a standard probability space which does not admit a perfect matching. However, if $\Delta$ is even, and if $G$ is a probability measure preserving graph, then there exists a measurable perfect matching in $G$

We take steps to extend this result to a $|S|$ edge coloring of $G$. The case where $\Gamma$ is abelian has been positively resolved by Weilacher \cite{weilacher2026boreledgecoloringsfinite}.

Given a graph $G$ on vertex set $X$, denote by $G^{\leq d}$ the following graph: $x\ G^{\leq d}\ y$ iff the graph distance from $x$ to $y$ in $G$ is $\leq d$. The \textbf{asymptotic separation index} of a Borel graph $G = (X,E)$, denoted $\text{asi(G)}$ is the least $n$ such that for any distance $D\in \N$, $X$ can be partitioned into $n+1$ parts $X = U_0\sqcup U_1 \sqcup\dots \sqcup U_n$ such that $G^{\leq D}\rest U_i$ has finite components. This notion was introduced in \cite{conley2023borel}.

Given a finite graph $H = (V,E)$ along with an equivalence relation $R\subseteq V^2$, an \textbf{independent tranversal} of $R$ is an independent set $I\subseteq V$ that meets every equivalence class. The following theorem of Haxell proves the existence of an independent transversal when each equivalence class is sufficiently large compared to the maximum degree: \begin{thm}[\cite{Haxell}]\label{thm:indep_trans}
    Let $H = (V,E)$ is a finite graph with degree bounded by $\Delta$. If $R\subseteq V^2$ is an equivalence relation on $V$ such that every class contains at least $2\Delta$ vertices, then there exists an independent transversal of $R$.
\end{thm}

\section{Results}\label{sec:proofs}

\begin{thm}\label{thm:finite_order}
    Let $\Gamma$ be a finitely generated group acting freely and in a Borel way on a standard Borel space $X$. Take $S\subseteq \Gamma$ to be a finite symmetric generating set such that the resulting Borel Schreier graph $G$ is bipartite, and one of the generators in $S$ has finite order. If $G$ has $\text{asi}(G) = 1$ then $G$ admits a Borel $|S|$ edge coloring.
\end{thm}
\begin{theoremproof}

\textbf{Case 1} If all elements of $S$ have finite order, and in particular $I\subseteq S$ is the set of involutions in $S$, then the graph $G$ decomposes into a disjoint union of $|S\setminus I|/2$ many Borel families of vertex-disjoint even cycles and $|I|$ many Borel families of non-incident edges. This can be $|S|$ colored by $2$ coloring each family of cycles with different colors for each family, then coloring each of the families of non-incident edges with one color for each family. This gives $2(|S\setminus I|/2) + |I| = |S|$ many colors.

\textbf{Case 2} We may assume then that at least one element of $S$ has infinite order. Let $S = \{\alpha_0,\alpha_0^{-1},\dots \alpha_{n-1},\alpha_{n-1}^{-1}, \beta_0,\dots \beta_m\}$, where each $\alpha_i$ has infinite order, and each $\beta_i$ has finite order. Let $S'\subseteq S$ be the subset containing the $\alpha_i^{\pm1}$ and $\beta_0^{\pm1}$. Note that $|S'|$ is either $2n+1$ or $2n+2$, depending on whether $\beta_0$ is an involution.

Consider the subgraph $G'\subseteq G$ of all the edges corresponding with a generator in $S'$. It suffice to edge color $G'$ using $|S'|$ many colors. This is because the complement of of $G'$ is the Schreier graph of the group $\langle S\setminus S'\rangle$ with generating set $S\setminus S'$, so Case 1 applies. Let $\Gamma' = \langle S' \rangle$. Let $G_\alpha$ be the subgraph generated by the edges corresponding to the $\alpha_i^{\pm1}$'s.

\begin{lem}\label{lem:HaxellForLines}
    There exists a constant $L$ such that for any finite collection of points $F\subseteq X$, there exists a finite subset of edges $I \subseteq G_\alpha\rest B_L(F)$ such that the edges in $I$ are at distance at least $D$ from each other in $G$ and for every $v\in F$, the $\alpha_i$ orbit of $v$ intersects $I$.
\end{lem}
\begin{lemmaproof}
We begin by roughly bounding the number of edges within distance $r$ of an edge: within
distance $r$ of a vertex $x$, there are at most $|S|^r$ many points, so at most $\frac{1}{2}|S|^{r+1}$ many edges. So within a radius $r$ of an edge $e$, there are at least $|S|^{r+1}$ many edges. Let $L = 2|S|^{D+1}$.

 Consider the finite graph $H = (V_H,E_H)$ whose vertex sets are the next $L$ many $\alpha_i$ edges following each element in $F$, that is $V_H = \{(\alpha_i^ks,\alpha_i^{k+1}s): s \in F, k \in \{0,\dots,L-1\}\}$, and say two edges are $E_H$ related if they are distance less than $D$ in $G$. Note that by the rough bound above, the degree's in this graph are bounded by $|S|^{D+1}$. Define equivalence relation $R$ on $V_H$ such that two edges are $R$ related if they belong to the same $\alpha_i$ orbit. Note that every equivalence class has at least $L$ many elements, so by \ref{thm:indep_trans} there exists an independent transversal $I\subseteq V_H$.

 Note that $I \subseteq V_H\subseteq G_\alpha\rest B_L(F)$ by definition, edges in $I$ are independent in $H$ so have at least distance $D$ from each other in $G$, and there is at least one edge in $I$ in each equivalence class of $H$, so in particular $I$ intersects the $\alpha_i$ orbit of each $s\in F$. 
\end{lemmaproof}
The following lemma is essentially the proof that Borel bipartite $\text{asi} = 1$ graphs are $\Delta+1$ Borel edge colorable as given by Bowen and Weilacher in \cite{definablekonig}.

\begin{lem}
    For any $D$ there is a Borel $2n+1$ coloring of $G_\alpha$ with colors $\{r_1,b_1,\dots, r_n,b_n, g\}$ such any $\alpha_i$ edge is colored either $r_i$, $b_i$ or $g$, and any two edges that get color $g$ are separated by distance at least $D$ in $G'$.
\end{lem}
\begin{lemmaproof}

Let $U_0$ and $U_1$ witness $\text{asi}(G) = 1$ for distance $(2n+1)(2L+D+1)$, where $L$ is from the statement of \ref{lem:HaxellForLines}. Let $B_i$ for $i\in \{1,\dots,n\}$ be such that $x \in B_i$ iff $d(x,U_0) = i(2L+D+1)$. Then the $B_i$’s are a collection of finite connected components each at least distance $2L+D+1$ from each other and any other component in $B_j$.

On each connected component $F_i\subseteq B_i$, select a maximal $F_i'\subseteq F_i$ such that no two elements in $F_i'$ are in the same $\alpha_i$ orbit. Using Lemma \ref{lem:HaxellForLines}, we know there exists a finite collection of $\leq D$ independent edges $I_i$ within $B_L(F_i)$ such that every $\alpha_i$ orbit intersecting $F_i$ intersects $I_i$. For each finite component $F_i$, we may select such a collection of edges in Borel way, call the selection $I_i(F_i)$. Color these edges $g$. 

Any two color $g$ edges $e$ and $h$ are at least distance $D$ from each other: either $g,h \in I_i(F_i)$ for the same component of $F_i$ of $B_i$, in which case $g$ and $h$ have distance at least $D$ by definition, or $g\in I_i(F_i)$ and $g\in I_j(F_j')$ for distinct components $F_i\in B_i$ and $F_j'\in B_j$ (here $i$ may equal $j$). By the previous comment, we know the distance from $F_i$ to $F_j'$ is at least $2L+D+1$, so the distance from $B_L(F_i)$ to $B_L(F_j')$ is at least $D+1$. 

Moreover, the $g$ colored edges intersect each $\alpha_i$ orbit infinitley many times: since each $U_0$ and $U_1$ component is finite, each $\alpha_i$ orbit must intersect infinitley many distinct $U_0$ components. Since any two $U_0$ components are seperated by a distance of at least $2n+1(2L+D)$, any $\alpha$ orbit must intersect $B_i$ infinitley many times, and therefore must intersect infinitley many connected components $F_i \subseteq B_i$. The $\alpha_i$ orbit will then intersect $I_i(F_i)$ for each such component $F_i$, these edges are colored with $g$.

Removing the color $g$ edges splits each $\alpha_i$ orbit into finite paths, which can be colored in a Borel way by alternating $r_i$ and $b_i$.
\end{lemmaproof}

Take $D = 2d+1$ in the above lemma where $d$ large enough so that for any two points $x$ and $y$ are at distance at least $d$, the $\beta_0$ orbit of $x$ and the $\beta_0$ orbit of $y$ are at distance at least $2$ from each other. Let $c$ be the resulting Borel partial edge coloring on $G'$.

If any $\beta_0$ orbit is incident to a color $g$ edge, say an $\alpha_i$ edge whose incident vertex in the $\beta_0$ orbit has $\alpha_i^{-1}$ edge colored $r_i$, re-color every edge of color $b_i$ incident to that $\beta_0$ orbit with color $g$. Then, every $\beta_0$ orbit is incident to $2n$ many colors exactly. Color the $\beta_0$ orbit with the remaining $1$ or $2$ colors, depending on whether $\beta_0$ is an involution.

\end{theoremproof}

In particular, since two ended groups have linear growth Schreier graphs \cite{bowen2022perfect}, and polynomial growth graphs admit $\text{asi} = 1$ by \cite{BERNSHTEYN_Poly_growth} (see \cite[Theorem 1.14]{bernshteyn2025borel}), we have that Theorem \ref{thm:finite_order} applies to two ended graphs.

\begin{cor}
    Let $\Gamma$ be a finitely generated group of the form $\Gamma = A *_F B$ where $F$ is index 2 normal subgroup in both $A$ and $B$. If $\Gamma$ acts freely and in a Borel way on a standard Borel space $X$, and $S\subseteq \Gamma$ is a finite set of generators such that the resulting Schreier graph $G$ is bipartite, then $G$ admits a Borel $|S|$ edge coloring.
\end{cor}

\begin{theoremproof}
    At least one element of $S$ must have finite order: Since $A *_F B$ is a finite extension of $\Z/2\Z * \Z/2\Z$, there exists a $\phi:A *_F B \to \Z/2\Z * \Z/2\Z$ is a surjective homomorphism with finite kernel. Then, if $S$ generates $\Gamma$, then $\phi(S)$ generates $\Z/2\Z * \Z/2\Z$, and since $\phi$ has finite kernel, any infinite order element of $S$ remains infinite order. So if $S$ is a generating set of $\Gamma$ with no elements of finite order, then $\phi(S)$ is a generating set of $ \Z/2\Z * \Z/2\Z$ with no elements of finite order. This is impossible, because, if $a,b$ are the standard generators of $\Z/2\Z * \Z/2\Z$, then the infinite order elements of $ \Z/2\Z * \Z/2\Z$ are alternating products of $a$ and $b$ whose first and final terms are different. The elements of this form are a subgroup which does not contain $a$ or $b$. The result then follows from theorem \ref{thm:finite_order}.
\end{theoremproof}

\begin{cor}\label{thm:simple}
    Let $\Gamma$ be a finitely generated two-ended group acting freely and in a Borel way on a standard Borel space $X$. Take $G$ to be the resulting Schreier graph. If $\Gamma$ equipped with a symmetric set of generators $S$ which make $G$ bipartite, and $\Gamma = \Z \ltimes \Delta$ with $|\Delta|$ even, and if $S$ contains an element of $\Delta$ viewed as a subset of $\Z \ltimes \Delta$, then $G$ admits a $|S|$ edge coloring.
\end{cor}
\begin{theoremproof}
Since $S$ contains an element of $\Delta$, this element must have finite order, so the result follows from \ref{thm:finite_order}.

\end{theoremproof}

\section{AI Statement}
Claude Opus 5.5 was used as a spell check and a reference finder for this paper.
\bibliographystyle{alpha}
\bibliography{bibliography}

\end{document}